\documentclass[11pt, reqno]{amsart} 
\usepackage{amsmath,amssymb,amsthm,amsfonts}
\usepackage{mathrsfs}
\usepackage{mathtools}
\usepackage{xcolor}
\usepackage[all,cmtip]{xy}

\usepackage{geometry}
\usepackage[style=alphabetic]{biblatex} 
\usepackage{hyperref}
\hypersetup{
    colorlinks,
    linkcolor={black},
    citecolor={black},
    urlcolor={black}
}

\theoremstyle{plain} 
\newtheorem{thm}{Theorem}[section]

\newtheorem{lem}[thm]{Lemma}
\newtheorem{prop}[thm]{Proposition}
\theoremstyle{definition}
\newtheorem{definition}[thm]{Definition}
\newtheorem{notation}[thm]{Notation}

\theoremstyle{remark}
\newtheorem{rem}[thm]{Remark}

\numberwithin{equation}{section}

\newcommand{\Q}{\mathbb{Q}}
\newcommand{\Z}{\mathbb{Z}}

\newcommand{\E}{\mathop{\mathbb{E}}}
\newcommand{\EE}{\mathbb{E}}
\newcommand{\PP}{\mathbb{P}}

\newcommand{\Cov}{\operatorname{Cov}}

\newcommand{\ind}{\mathbf{1}}

\DeclarePairedDelimiter{\abs}{\lvert}{\rvert}

\title[Szemer\'edi's theorem via communication complexity]{A short proof of Szemer\'edi's theorem via communication complexity}

\author{Zi Li Lim}
\address{School of Mathematics, Georgia Institute of Technology, Atlanta, GA 30332, USA}
\email{zlim43@gatech.edu}

\begin{document}

\maketitle

\begin{abstract}
We present a short proof of Szemer\'edi's theorem via communication complexity. The key ingredient is a communication complexity version of the regularity lemma.
\end{abstract}

\section{Introduction}\label{sec: introduction}

\subsection{AI statement}

The proof was found by using ChatGPT Astra 6.3, and the manuscript was written by a human. The author was experimenting with how to use AI models to deepen the understanding of the currently known theorems, such as Szemer\'edi's theorem. AI models were also used for proofreading, finding references and checking English grammar.

\subsection{Introduction}

Szemer\'edi \cite{Szemeredi} proved the following celebrated theorem on finding arithmetic progressions in dense sets. 

\begin{thm}[Szemer\'edi]\label{thm: szemeredi}
    Let $A$ be a subset of the positive integers with positive upper density, i.e., $\limsup_{N\rightarrow\infty} \frac{|A\cap\{1,2,...,N\}|}{N}>0$. Then, $A$ contains arbitrarily long arithmetic progressions with nonzero common differences.
\end{thm}

Szemer\'edi's proof was combinatorial, culminating in Szemer\'edi's regularity lemma \cite{Sze78}. Subsequently, several proofs using different areas of mathematics were discovered, including an ergodic theory proof by Furstenberg \cite{Furstenberg}, a higher order Fourier analysis proof by Gowers \cite{Gowers_quadratic, Gowers_higher}, and a hypergraph theory proof by Gowers \cite{Gowers_hypergraph} and independently by Nagle, R\"{o}dl, Schacht and Skokan \cite{Rodl_Skokan, Nagle_Rodl_Schacht} (Tao \cite{Tao06} also gave a different proof of this hypergraph approach).

It was known that there is some connection between finding arithmetic progressions and communication complexity. Chandra, Furst and Lipton \cite{CFL83} used the lower bounds for the largest set lacking arithmetic progressions to bound a certain complexity quantity in communication problems. Kelley and Meka \cite{KM23} applied the ideas in communication complexity to prove a quasi-polynomial bound for sets lacking three-term arithmetic progressions. However, to the best of our knowledge, a proof of Szemer\'edi's theorem in full generality based on communication complexity is not known.

In this manuscript, we present a short proof of Szemer\'edi's theorem via communication complexity found by using ChatGPT Astra. The key ingredient is a communication complexity version of the regularity lemma. Perhaps it is a bit surprising that the formulation and proof of this regularity lemma are fairly short; only basic probability is needed and no intricate technique is present. It turns out that the difficulties lie in the \emph{concepts} in communication complexity theory, and once these concepts are clarified, the proof follows through smoothly.

Another proof of Szemer\'edi's theorem via ``tensors" was found by using ChatGPT Astra as well, which we plan to write up in future. Given the recent advance in computational complexity theory discovered by AI, which played a crucial role in the resolutions of long-standing problems in number theory, including the Riemann Hypothesis and the BSD conjectures, perhaps it is natural to wonder if computational complexity theory can bring in new perspectives on understanding ergodic theory, higher order Fourier analysis and hypergraph theory. In a way, this manuscript can be viewed as an attempt to do so.

This manuscript is organized as follows. We discuss some background in communication complexity in Section \ref{sec: background}. The regularity lemma is stated in Section \ref{sec: regularity} and proved in Section \ref{sec: proofs}.

\section{Background in communication complexity}\label{sec: background}

In 1983, theoretical computer scientists Chandra, Furst and Lipton \cite{CFL83} introduced the Number-on-Forehead model in communication complexity, and discovered an unexpected connection between communication complexity and Ramsey theory.

Consider the following thought experiment. Suppose Alice, Bob and Charlie are assigned a number from $\Z/N\Z$ on each of their foreheads. They can only see the numbers on the other people's foreheads, but not the number on their own. Moreover, they don't know how these numbers are distributed, which could be fairly random or highly structured or somewhere in between.

Let's say they want to build a machine to communicate and determine if the sum of the numbers on their foreheads is zero. Of course, they could just report all the numbers they see to the machine, but this is not quite economical when the cost of communication is high, since $N$ could be a large number and it costs $\log_2 N$ bits to send a number. To save money, they decided that they will all send $1$ bit at the same time, so each of them will send a YES or NO to the machine, and the machine will light up and claim that they have a zero-sum only when three YES votes are received. As a trade-off for saving money, they are fine with the machine being not perfect; to be reasonable, they are willing to settle for a machine that is correct for a positive proportion of time, and does not produce ridiculously many false positive results. But is this reasonably good machine even possible?

Consider two distributions of the numbers on their foreheads $\PP$ and $\Q$, where $\PP$ assigns numbers uniformly and independently, and $\Q$ draws from the numbers that have zero-sum uniformly. Under the distribution $\Q$, since the probability of having zero-sum is $100\%$, for a machine to be called reasonably good, it should light up at least $0.01\%$ (say) of the time. Under the distribution $\PP$, since the probability of having zero-sum is $1/N$, any reasonably good machine should not light up for a positive proportion of time and produce a ridiculous number of false positive results. It turns out that there is some limitation in communication complexity forbidding the existence of a machine that can perform reasonably well under both $\PP$ and $\Q$. Surprisingly, this information theoretic limitation can be used to deduce Szemer\'edi's theorem!

To state this limitation in communication complexity more precisely, we now introduce some notation and terminology. Let $k\geq 2$ be an integer, and write $I=\{0,1,...,k-1\}$. Let $\Omega=\prod_{i\in I} \mathcal{X}_i$ be a sample space, where each $\mathcal{X}_i$ is a nonempty finite set.

\begin{definition}[$S$-events]
    Let $S\subsetneq I$. An $S$-\emph{event} $H$ is an event that only depends on the variables with indices in $S$. More formally, this means that
    \begin{equation*}
        H=H'\times \prod_{i\in I\setminus S} \mathcal{X}_i\qquad\text{for some}\qquad H'\subseteq\prod_{i\in S} \mathcal{X}_i.
    \end{equation*}
\end{definition}

The following lemma is the precise statement of the aforementioned limitation in communication complexity.

\begin{lem}[Transfer of acceptance]\label{lem: transfer}
    Let $k\geq 2$ be an integer, and write $I=\{0,1,...,k-1\}$. Let $0<\delta\leq 1$. There exists a constant $c(k,\delta)>0$ such that the following is true.

    Let $\Omega=\prod_{i\in I} \mathcal{X}_i$ be a sample space, where each $\mathcal{X}_i$ is a nonempty finite set. Let $\Q$ be a probability law on $\Omega$ and $\PP$ be a product law on $\Omega$ with full support such that
    \begin{equation*}
        \PP(H)=\Q(H)\qquad\text{for all $S\subsetneq I$ and all $S$-events $H$.}
    \end{equation*}
    For each $i\in I$, let $A_i$ be an $I\setminus\{i\}$-event such that
    \begin{equation*}
        \Q(\cap_{i\in I} A_i)\geq \delta.
    \end{equation*}
    Then, we have
    \begin{equation*}
        \PP(\cap_{i\in I} A_i)\geq c(k,\delta).
    \end{equation*}
\end{lem}

\begin{rem}
    The transfer of acceptance lemma can be interpreted in this way. The integer $k$ is the number of people involved in the communication (so Alice, Bob and Charlie correspond to $k=3$). The outcome of $\Omega$ is the numbers on the foreheads. The events $A_i$ consists of the outcome that they say YES, so $\cap_{i\in I} A_i$ means all YES. The condition that $\PP(H)=\Q(H)$ for all $S\subsetneq I$ and all $S$-events $H$ means that each individual cannot tell apart $\PP$ and $\Q$ by what he or she observed. In the zero-sum thought experiment, the lower bound of $\Q(\cap_{i\in I} A_i)$ means that the machine is correct for a positive proportion of time, and the lower bound of $\PP(\cap_{i\in I} A_i)$ means that the machine produces ridiculously many false positive results.
\end{rem}

Now we explain how the transfer of acceptance lemma can imply Szemer\'edi's theorem by designing a communication protocol that counts the arithmetic progressions. We will deduce the following counting form of Szemer\'edi's theorem assuming the transfer of acceptance lemma. (By embedding $\{1,2,...,N\}$ into $\Z/2N\Z$, the counting form of Szemer\'edi's theorem recovers the qualitative statement of Szemer\'edi's theorem.)

\begin{thm}[Szemer\'edi's theorem, counting form]\label{thm: szemeredi counting form}
    Let $k\geq 3$ be an integer and $0<\delta\leq 1$. There exists a constant $c(k,\delta)>0$ such that the following is true.

    Let $A\subseteq \Z/N\Z$ with $|A|\geq \delta N$. Then, we have
    \begin{equation*}
        |\{(a,d)\in(\Z/N\Z)^2:a,a+d,a+2d,...,a+(k-1)d\in A\}|\geq c(k,\delta)N^2.
    \end{equation*}
\end{thm}

\begin{proof}[Proof of Theorem \ref{thm: szemeredi counting form} assuming transfer of acceptance lemma]
    Let $I=\{0,1,...,k-1\}$, $\mathcal{X}_i=\Z/N\Z$ for $0\leq i\leq k-1$, and $\PP$ be the uniform probability law on $\Omega=\prod_{i\in I}\mathcal{X}_i$. For every $0\leq i\leq k-1$, let $X_i$ be the random variable that outputs the $i$-th coordinate, that is, $X_i(x)=x_i$ for all $x=(x_0,x_1,...,x_{k-1})\in\Omega$. Define the probability law $\Q$ by
    \begin{equation*}
        \Q(\cdot)=\PP(\;\cdot\mid X_0+X_1+...+X_{k-1}=0).
    \end{equation*}

    To check that $\PP(H)=\Q(H)$ for all $S\subsetneq I$ and all $S$-events $H$, it suffices to verify the condition for $S$ that is of the form $I\setminus\{i\}$ for some $i$. Without loss of generality, say $S=I\setminus\{0\}$ and $H=\{X_1=x_1,...,X_{k-1}=x_{k-1}\}$ for some $x_1,...,x_{k-1}$. Then,
    \begin{equation*}
        \PP(X_1=x_1,...,X_{k-1}=x_{k-1})=\frac{1}{N^{k-1}}=\Q(X_1=x_1,...,X_{k-1}=x_{k-1}).
    \end{equation*}

    Let
    \begin{equation*}
        U=\sum_{j=0}^{k-1} jX_j,\qquad D=\sum_{j=0}^{k-1} X_j,\qquad A_i=\{U-iD\in A\}.
    \end{equation*}
    Note that for any $0\leq i\leq k-1$, the event $A_i$ is an $I\setminus\{i\}$-event, since $U-iD$ does not involve $X_i$.

    Observe that
    \begin{equation*}
        \Q(\cap_{i\in I}A_i)=\frac{|A|}{N}\geq \delta.
    \end{equation*}

    On the other hand, for any $u,d\in\Z/N\Z$, we have $\PP(U=u,D=d)=1/N^2$, since once $X_2,X_3,...,X_{k-1}$ are determined, $X_1$ is determined by $u$ and then $X_0$ is determined by $d$. Thus,
    \begin{equation*}
        \PP(\cap_{i\in I}A_i)=\frac{1}{N^2}\sum_{u,d}\prod_{i=0}^{k-1}\ind_A(u-id)\geq c(k,\delta)
    \end{equation*}
    for some constant $c(k,\delta)>0$ by the transfer of acceptance lemma.
\end{proof}

\section{Local prediction regularity lemma}\label{sec: regularity}

In this section, we will state a communication complexity version of the regularity lemma. Heuristically it says that one can use local/partial information to recover the global/complete information in an efficient way most of the time. We introduce a few definitions before stating the regularity lemma.

Let $k\geq 2$ be an integer, and write $I=\{0,1,...,k-1\}$. Let $\Omega=\prod_{i\in I} \mathcal{X}_i$ be a sample space, where each $\mathcal{X}_i$ is a nonempty finite set. Let $\PP$ be a product law on $\Omega$. For any $S\subsetneq I$, write $\mathcal{X}_S=\prod_{i\in S} \mathcal{X}_i$. If $x=(x_i)_{i\in I}\in\Omega$, write $x_S=(x_i)_{i\in S}$.

\begin{definition}[Downward-closedness] 
    Let $\mathcal{F}$ be a family of nonempty proper subsets of $I$. We call $\mathcal{F}$ \emph{downward-closed} if for any $f\in\mathcal{F}$ and $\emptyset \neq g\subsetneq I$ with $g\subseteq f$, we have $g\in \mathcal{F}$.
\end{definition}

\begin{definition}[Messages, transcripts and cells]
    Let $\emptyset\neq f\subsetneq I$. A \emph{message} $M$ on $f$ is a function $M:\mathcal{X}_f\longrightarrow\mathcal{M}$ that maps into some finite set $\mathcal{M}$. We say that $M$ has at most $q$ values if $|\mathcal{M}|\leq q$.

    Let $\mathcal{F}$ be a downward-closed family of nonempty proper subsets of $I$. A \emph{transcript} $T=(M_f:\mathcal{X}_f\longrightarrow \mathcal{M}_f)_{f\in \mathcal{F}}$ on $\mathcal{F}$ is a collection of messages $M_f:\mathcal{X}_f\longrightarrow \mathcal{M}_f$ on elements in $\mathcal{F}$. For any $x\in\Omega$, we write $T(x)=(M_f(x_f))_{f\in \mathcal{F}}$.

    For any realized $t$, we call the event $\{T=t\}$ a \emph{cell}. Hence, a transcript gives a partition of the sample space $\Omega$ into cells.
\end{definition}

\begin{notation}
    Let $S\subsetneq I$ and $T=(M_f:\mathcal{X}_f\longrightarrow \mathcal{M}_f)_{f\in \mathcal{F}}$ be a transcript. We will use $T[S]$ to denote the transcript
    \begin{equation*}
        (M_f:\mathcal{X}_f\longrightarrow \mathcal{M}_f)_{f\in \mathcal{F}, f\subseteq S}.
    \end{equation*}
    Similarly, let $t=T(x)$ for some $x$, then we write $t[S]=(M_f(x_f))_{f\in\mathcal{F}, f\subseteq S}$.
    Moreover, for any realized $t$, we will use $\PP_t$ to denote the probability law conditioned on the event $\{T=t\}$, so
    \begin{equation*}
        \PP_t(\cdot)=\PP(\;\cdot\mid T=t)\qquad\text{and similarly}\qquad\PP_{t[S]}(\cdot)=\PP(\;\cdot\mid T[S]=t[S]).
    \end{equation*}    
    Finally, as usual in probability theory, if $X,Y$ are random variables and $E$ is an event, then $\E[X\mid Y]$ means the random variable sending the outcome $\omega$ to $\E[X\mid Y=Y(\omega)]$, and $\PP(E\mid Y)$ means the random variable sending the outcome $\omega$ to $\PP[E\mid Y=Y(\omega)]$.
\end{notation}

\begin{definition}[Refinement]
    Let $\emptyset\neq f\subsetneq I$, and $M$ be a message on $f$. A message $M'$ on $f$ is called a \emph{refinement} of $M$ if for any $x,y\in \mathcal{X}_f$ with $M'(x)=M'(y)$, we have $M(x)=M(y)$.

    A transcript $T'=(M'_f:\mathcal{X}_f\longrightarrow \mathcal{M}'_f)_{f\in \mathcal{F}}$ is a \emph{refinement} of a transcript $T=(M_f:\mathcal{X}_f\longrightarrow \mathcal{M}_f)_{f\in \mathcal{F}}$ if $M'_f$ is a refinement of $M_f$ for all $f\in\mathcal{F}$. Note that $T'$ partitions the cells of $T$ into smaller cells.
\end{definition}

\begin{definition}[$\varepsilon$-cost]
    Let $\varepsilon>0$ and $E\subseteq \Omega$ be an event. We say that $E$ has $\varepsilon$-\emph{cost} if
    \begin{equation*}
        E\subseteq\bigcup_j E_j\qquad\text{and}\qquad \sum_j \PP(E_j)\leq \varepsilon
    \end{equation*}
    where each $E_j$ is an $S_j$-event for some $S_j\subsetneq I$.
\end{definition}

\boxed{\textbf{Set-up:}} To avoid lengthy repetitions in the statements of lemmas in this section, we collect our notation and set-up here at once. Let $k\geq 2, r\geq 0, q\geq 1$ be integers. Write $I=\{0,1,...,k-1\}$.
\begin{itemize}
    \item Let $\Omega=\prod_{i\in I} \mathcal{X}_i$ be a sample space, where each $\mathcal{X}_i$ is a nonempty finite set. Let $\PP$ be a product law on $\Omega$ with full support. (Here, the full support condition is not particularly important; it is assumed so that we can condition on any nonempty event conveniently.)
    \item Let $\mathcal{F}$ be a downward-closed family of nonempty proper subsets of $I$, with $|\mathcal{F}|\leq r$. Let $U$ be a transcript on $\mathcal{F}$ with at most $q$ values per message.
\end{itemize}

Now we are ready to state the regularity lemma.

\begin{lem}[Local prediction regularity lemma $(R_r)$]
    Let $0<\varepsilon\leq 1$. There exist a constant $K_{r,k}(q, \varepsilon)$, a refinement $T$ of $U$ with at most $K_{r,k}(q, \varepsilon)$ values per message, and a subset $E\subseteq \Omega$ with $\varepsilon$-cost such that the following is true.
    
    Let $x\notin E$ and $t=T(x)$. Then, we have
    \begin{equation*}
        |\PP_t(H)-\PP_{t[S]}(H)|\leq \varepsilon
    \end{equation*}
    for all $S\subsetneq I$ and all $S$-events $H$.
\end{lem}

\begin{rem}
    The constants $K_{r,k}(q,\varepsilon)$ actually can be chosen independently of $r$; it is formulated this way since we will prove the regularity lemma by induction on $r$.
\end{rem}

To explain the local prediction regularity lemma heuristically, we consider the following thought experiment. Let $X_0,X_1,X_2$ be uniform independent random variables on $\{1,2,...,N\}$, where $N$ is divisible by $100$. Let $U$ be the transcript consisting of the following messages
\begin{equation*}
    M_{\{0,1\}}=\ind_{X_0=X_1},\qquad M_{\{0,2\}}=\ind_{X_0=X_2},\qquad M_{\{0\}}=M_{\{1\}}=M_{\{2\}}=\mathrm{constant}\;1.
\end{equation*}
Suppose $S=\{1,2\}$ and we are interested in predicting whether the event $H=\{X_1=X_2\text{ mod $100$}\}$ will happen. We regard the transcript as our cheat sheet; our ability to predict an event changes when we are given some information from the transcript. If we are given that
\begin{equation*}
    U=(M_{\{0,1\}},M_{\{0,2\}},M_{\{0\}},M_{\{1\}},M_{\{2\}})=(1,1,1,1,1)
\end{equation*}
then $\PP(H\mid U=(1,1,1,1,1))=1$ since the information on $M_{\{0,1\}}$ and $M_{\{0,2\}}$ tells us that $X_0=X_1$ and $X_0=X_2$, so $X_1$ must be the same as $X_2$. However, if we are only allowed to consult the restricted transcript $U[S]=(M_{\{1\}},M_{\{2\}})$, we only have trivial messages and no information can be extracted, so $\PP(H\mid U[S]=(1,1))=1/100$. Thus, the predictions provided by $U$ and $U[S]$ are rather far apart, since $U[S]$ only has local/partial information compared to $U$.

Nevertheless, to fix this situation, we refine $U$ to obtain a new transcript $T$ by allowing $100$ values for messages $M_{\{1\}}$ and $M_{\{2\}}$, that is
\begin{equation*}
    M_{\{1\}}=X_1\text{ mod }100,\qquad M_{\{2\}}=X_2\text{ mod }100.
\end{equation*}
After refinement, the new transcript $T$ says the same as the restricted transcript $T[S]$ about $H$. Informally, we store the partial information locally on $M_{\{1\}},M_{\{2\}}$, and this is enough to recover the global/complete information regarding $H$. It turns out that it is possible to do this most of the time. \emph{Heuristically, the regularity lemma says that within $\varepsilon$-error, one can record local/partial information, that is needed to recover global/complete information, only using finite extra space.}

\begin{rem}
    In fact, the hypergraph regularity lemma and the local prediction regularity lemma can imply each other. However, despite sharing common features, we think, their perspectives and philosophies are different. 
\end{rem}

Next, we state a companion lemma, which can be thought of as the communication complexity version of the counting lemma.

\begin{lem}[Cell mass $(M_r)$] Let $0<\varepsilon\leq 1$. There exists a constant $c_{r,k}(q,\varepsilon)>0$ and a subset $E\subsetneq \Omega$ with $\varepsilon$-cost such that the following is true.

Let $x\notin E$ and $u=U(x)$. Then, we have
\begin{equation*}
    \PP(U=u)\geq c_{r,k}(q,\varepsilon).
\end{equation*} 
\end{lem}

\begin{rem}
    By the pigeonhole principle, one can show that the cells with small mass have small $\PP$-probability straightforwardly. Heuristically, the cell mass lemma says that not only do they have small $\PP$-probability, but they also have $\varepsilon$-cost, so they are small enough that they can be covered by ``local events" that rarely happen.
\end{rem}

The cell mass lemma is strong enough to deduce the transfer of acceptance lemma immediately. As a remark, we can view the transfer of acceptance lemma as a communication complexity version of the removal lemma.

\begin{proof}[Proof of transfer of acceptance lemma assuming cell mass lemma]
    We will define a transcript $U$ to record the membership of $A_i$ for $i\in I$. Let $M_{I\setminus\{i\}}=\ind_{A_i}$ be the message on $I\setminus\{i\}$ for every $i\in I$. If $e$ is a nonempty proper subset of $I$, and not of the form $I\setminus\{i\}$, we consider the constant message $M_e=\ind$ (so no information is needed from these subsets). Let $U$ be the transcript that consists of all these messages, so $U$ is a transcript on the nonempty proper subsets of $I$ with at most $2$ values per message.

    Apply the cell mass lemma $M_{2^k-2}$ with transcript $U$, probability law $\PP$ and parameters $q=2, \varepsilon=\delta/2$ to obtain a lower bound $c_{2^k-2,k}(2,\delta/2)$ and an exceptional set $E$ with $\delta/2$-cost. Note that $\Q(E)\leq \delta/2$ since $\Q$ and $\PP$ agree on all events depending only on a proper subset of $I$, and $E$ has $\delta/2$-cost. Hence, we can pick $x\in(\cap_{i\in I}A_i)\setminus E$ and conclude that
    \begin{equation*}
        \PP(\cap_{i\in I}A_i)=\PP(U=U(x))\geq c_{2^k-2,k}(2,\delta/2).
    \end{equation*}
\end{proof}

The local prediction regularity lemma and the cell mass lemma will be proved in conjunction, by induction on $r$. For each induction step $r$, we will prove them for all $q$ and $\varepsilon$. The base cases $R_0,M_0$ are vacuous. We will prove $M_r$ assuming $R_{r-1},M_{r-1}$ in the rest of this section (this step is easier, and helpful for reading the next section). The proof of $R_r$ assuming $R_{r-1},M_{r-1}$, which is the technical heart of the proof, will be deferred to next section.   

\begin{proof}[Proof of $(R_{r-1},M_{r-1}\implies M_r)$]
    Let $e$ be an inclusion-maximal element in $\mathcal{F}$ (so $e\nsubseteq f$ for any $e\neq f\in\mathcal{F}$), and $Y:\mathcal{X}_e\longrightarrow\mathcal{Y}$ be the message of $U$ on $e$. After removing $e$, the family $\mathcal{F}\setminus\{e\}$ is still downward-closed, and has at most $r-1$ elements. Denote the restriction of $U$ to $\mathcal{F}\setminus\{e\}$ by $B_0$.
    
    Applying the local prediction regularity lemma $R_{r-1}$ to $B_0$ with $q$ values and $\varepsilon/20q$ accuracy gives a refinement $B$ of $B_0$ with at most $K=K_{r-1,k}(q,\varepsilon/20q)$ values per message and an exceptional set $F$ with $\varepsilon/20q$-cost. Then, applying the cell mass lemma $M_{r-1}$ to $B$ with $K$ values and $\varepsilon/20q$ accuracy gives a lower bound $c=c_{r-1,k}(K,\varepsilon/20q)$ for the mass of most cells of $B$ and another exceptional set $F'$ with $\varepsilon/20q$-cost.
    
    Let    
    \begin{equation*}
    F''=\{x\in\Omega:\PP(Y=Y(x)\mid B[e]=B[e](x))\leq \varepsilon/10q\}.
    \end{equation*}
    We claim that $\PP(F'')\leq \varepsilon/10$. To see this, write $F''=\bigsqcup_{(y,\beta)\in\mathcal{A}}\{Y=y,B[e]=\beta\}$ for some index set $\mathcal{A}$. Note that for any $(y,\beta)\in\mathcal{A}$,
    \begin{equation}\label{eq: cell mass 1}
        \PP(Y=y,B[e]=\beta)=\PP(Y=y\mid B[e]=\beta)\PP(B[e]=\beta)\leq\frac{\varepsilon}{10q}\PP(B[e]=\beta).
    \end{equation}
    Summing over $\mathcal{A}$ gives $\PP(F'')\leq \varepsilon/10$. Moreover, the set $F''$ only depends on $e$, so $F''$ has $\varepsilon/10$-cost.

    The union $F\cup F'\cup F''$ has $\varepsilon$-cost and will be our exceptional set. Let $x\notin F\cup F'\cup F''$, and write $U(x)=u,B(x)=b,Y(x)=y$. Then,
    \begin{equation*}
        \PP(U=u)\geq \PP(B=b,Y=y)=\PP(B=b)\PP(Y=y\mid B=b)\geq c\PP(Y=y\mid B=b).
    \end{equation*}
    Meanwhile, the regularity of $B$ and the construction of $F''$ yield
    \begin{equation*}
        \PP(Y=y\mid B=b)\geq \PP(Y=y\mid B[e]=b[e])-\frac{\varepsilon}{20q}\geq \frac{\varepsilon}{20q}.
    \end{equation*}
    Therefore, we have $\PP(U=u)\geq c\varepsilon/20q$.
\end{proof}

\section{Proofs}\label{sec: proofs}

In this section, we will prove $R_r$ assuming $R_{r-1},M_{r-1}$, completing the induction. The overview of the strategy is as follows. Roughly speaking, the regularity lemma is about recording the local information in a space-efficient way. We will run a greedy algorithm to add the missing information to the transcript, and this algorithm will terminate in finitely many rounds thanks to an energy increment.

In addition to the set-up outlined in the previous section, we introduce some more notation that will be used throughout this section. 

Let $\tilde{q}\geq 1$ be an integer. Let $e$ be an inclusion-maximal element in $\mathcal{F}$. Let $B_0$ be a transcript on $\mathcal{F}\setminus\{e\}$ with at most $\tilde{q}$ values per message, and $Y:\mathcal{X}_e\longrightarrow\mathcal{Y}$ be a message on $e$ with at most $q$ values. (Here, $\tilde{q}$ is allowed to be much larger than $q$ for the purposes of induction.)

Applying the local prediction regularity lemma $R_{r-1}$ to $B_0$ with $\tilde{q}$ values and $\varepsilon^2/200q$ accuracy gives a refinement $B$ of $B_0$ with at most $K=K_{r-1,k}(\tilde{q},\varepsilon^2/200q)$ values per message and an exceptional set $F$ with $\varepsilon^2/200q$-cost. Then, applying the cell mass lemma $M_{r-1}$ to $B$ with $K$ values and $\varepsilon^2/200q$ accuracy gives a lower bound $c=c_{r-1,k}(K,\varepsilon^2/200q)$ for the mass of most cells of $B$ and another exceptional set $F'$ with $\varepsilon^2/200q$-cost.

By putting $B,Y$ together, we have a transcript $T=(B,Y)$ on $\mathcal{F}$ which serves as a potential candidate to satisfy the requirement in the regularity lemma $R_r$. However, the transcript $T$ might not work immediately, and we need to perform several rounds of iterations of refinements.

Let
\begin{equation}\label{eq: exceptional set}
    F''=\{x\in\Omega:\PP(Y=Y(x)\mid B[e]=B[e](x))\leq \varepsilon/10q\}.
\end{equation}
As in the proof of inequality \eqref{eq: cell mass 1}, we have $\PP(F'')\leq \varepsilon/10$, and $F''$ only depends on $e$, so $F''$ has $\varepsilon/10$-cost and hence can be safely discarded.

Let
\begin{equation*}
    \mathcal{D}=\left\{
    \begin{aligned}
        x\in \Omega\setminus(F\cup F'\cup F''):&|\PP_t(H)-\PP_{t[S]}(H)|>\varepsilon\text{ for some $S\subsetneq I$}\\
        &\quad\text{and some $S$-event $H$ with $t=T(x)$}
    \end{aligned}
    \right\}
\end{equation*}
so $\mathcal{D}$ is the set of all outcomes outside $F,F',F''$ where the regularity fails.

Informally, the transcript $B$ has regularity thanks to induction, but the entire transcript $T=(B,Y)$ might not be as regular. If the regularity fails at some $x\in\mathcal{D}$, it means that $Y$ contains some crucial information that can predict a certain event, and losing it changes our prediction ability. In other words, this certain event has some correlation with $Y$, and the following proposition is the rigorous statement of this heuristic.

\begin{prop}[Failure of regularity implies correlation]\label{prop: correlation}
    Let $x\in\mathcal{D}$, and write $B(x)=b,Y(x)=y$. There exist $S\subsetneq I$ with $e\nsubseteq S$, and an $S$-event $H$ such that
    \begin{equation*}
        \Cov_{\PP_b}(Y=y,H)>\frac{\varepsilon^2}{40q}.
    \end{equation*}
\end{prop}

\begin{proof}
    Let $S\subsetneq I$ and $H$ be an $S$-event such that the regularity fails at $x$, i.e., $|\PP_t(H)-\PP_{t[S]}(H)|>\varepsilon$, where $t=T(x)=(b,y)$.

    \textbf{Case $1$} (When $e\subseteq S$): In this case, we have $T[S]=(B[S],Y)$. In fact, we will show that Case $1$ cannot happen; intuitively this is because we have regularity for $B$ and get to keep the information of $Y$ while restricting from $T$ to $T[S]$. Note that
    \begin{align*}
        \abs{\PP_t(H)-\PP_{t[S]}(H)}&=\abs{\PP_b(H\mid Y=y)-\PP_{b[S]}(H\mid Y=y)}=\abs*{\frac{\PP_b(H,Y=y)}{\PP_b(Y=y)}-\frac{\PP_{b[S]}(H,Y=y)}{\PP_{b[S]}(Y=y)}}\\
        &\leq \abs*{\frac{\PP_b(H,Y=y)-\PP_{b[S]}(H,Y=y)}{\PP_b(Y=y)}}+\abs*{\frac{\PP_b(Y=y)-\PP_{b[S]}(Y=y)}{\PP_b(Y=y)}}\\
        &\leq \frac{2}{\PP_b(Y=y)}\frac{\varepsilon^2}{200q}
    \end{align*}
    since we had applied the regularity lemma $R_{r-1}$ to obtain $B$ with accuracy $\varepsilon^2/200q$, and both $H,\{Y=y\}$ are $S$-events.
    By regularity of $B$ again and the construction \eqref{eq: exceptional set}, we have
    \begin{equation}\label{eq: correlation 1}
        \PP_b(Y=y)\geq \PP_{b[e]}(Y=y)-\frac{\varepsilon^2}{200q}> \frac{\varepsilon}{10q}-\frac{\varepsilon^2}{200q}\geq\frac{\varepsilon}{20q}.
    \end{equation}
    Thus, we deduce that
    \begin{equation*}
        \abs{\PP_t(H)-\PP_{t[S]}(H)}\leq \frac{\varepsilon}{5}
    \end{equation*}
    which is impossible.

    \textbf{Case $2$} (When $e\nsubseteq S$): In this case, we have $T[S]=B[S]$. By replacing $H$ with its complement if needed, we may assume
    \begin{equation*}
        \PP_t(H)-\PP_{t[S]}(H)>\varepsilon.
    \end{equation*}
    Hence,
    \begin{equation*}
        \PP_b(H\mid Y=y)>\PP_{b[S]}(H)+\varepsilon\geq \PP_b(H)-\frac{\varepsilon^2}{200q}+\varepsilon\geq \PP_b(H)+\frac{\varepsilon}{2}
    \end{equation*}
    where the second to last inequality follows from the regularity. Multiplying by $\PP_b(Y=y)$ and applying \eqref{eq: correlation 1} yield
    \begin{equation*}
        \Cov_{\PP_b}(Y=y,H)\geq \PP_b(Y=y)\frac{\varepsilon}{2}>\frac{\varepsilon^2}{40q}.
    \end{equation*}    
\end{proof}

We would like to add the information contained in $H$ in Proposition \ref{prop: correlation} to the transcript $T$. However, we are only allowed to add information to the messages on the elements of $\mathcal{F}$, and $S$ might not be in $\mathcal{F}$. To remedy this, we use the following classical technique in probability/information theory to extract the information contained in $H$ that is relevant to $\mathcal{F}$.

\begin{prop}[Sampling completion]\label{prop: sampling completion}
    Let $\mathcal{U}\times\mathcal{V}$ be a finite sample space with a product law $\PP$. Denote the random variables that output the corresponding coordinates by $U,V$, so $U(u,v)=u,V(u,v)=v$ for all $(u,v)\in\mathcal{U}\times\mathcal{V}$. Let $E,H$ be events with $\PP(E)>0$, and $A$ be a $U$-event. Define the probability $P(\cdot)=\PP(\;\cdot\;|E)$.

    For any integer $L\geq 1$, there exists a fixed list $\mathbf{V}=(v_1,v_2,...,v_L)$ of elements in $\mathcal{V}$ such that the following is true.

    Define the random variable $W_{\mathbf{V}}$ on $\mathcal{U}$ by
    \begin{equation*}
        W_{\mathbf{V}}(u)=\begin{cases}
            \ind_H(u,v_j),\text{ where $j$ is the smallest index such that $(u,v_j)\in E$}\\
            0,\text{ if no such $j$ exists}
        \end{cases}
    \end{equation*}
    Then, we have
    \begin{equation*}
        \Cov_P(A,\{W_{\mathbf{V}}(U)=1\})\geq \Cov_P(A,H)-\frac{1}{(L+1)\PP(E)}.
    \end{equation*}
\end{prop}

\begin{rem}
    The notation in Proposition \ref{prop: sampling completion} is slightly heavy; to clarify, $W_{\mathbf{V}}(U)$ means the composition of random variables $W_{\mathbf{V}}$ and $U$, and $\{W_{\mathbf{V}}(U)=1\}$ is the event that $W_{\mathbf{V}}(U)$ takes the value $1$. To motivate this proposition, consider the following thought experiment. Suppose we know that $A$ correlates with $H$ given $E$, so $H$ can be used to predict $A$. Since $A$ is a $U$-event, we wonder if there is a proxy for $H$ which is a $U$-event and can still be used to predict $A$. In a way, the random variable $W_{\mathbf{V}}(U)$ is a proxy for $H$ such that
    \begin{enumerate}
        \item The event $\{W_{\mathbf{V}}(U)=1\}$ is a $U$-event, and can be determined by finite computations involving only $H$ and $E$.
        \item The event $\{W_{\mathbf{V}}(U)=1\}$ preserves the correlation with $A$ approximately.
    \end{enumerate}
    Informally, we construct this proxy by repeated sampling from $\mathcal{V}$ to ``artificially complete" the missing information in $\mathcal{V}$.
\end{rem}

\begin{proof}[Proof of Proposition \ref{prop: sampling completion}]
    Let $\mu,\nu$ be the probability laws on $\mathcal{U},\mathcal{V}$ respectively. Sample $\mathbf{V}=(v_1,v_2,...,v_L)$ from $\mathcal{V}$ independently $L$ times with probability law $\nu$. For any $u\in\mathcal{U}$, define
    \begin{align*}
        &\tau(u)=\nu(\;\{(v\in\mathcal{V}):(u,v)\in E\}\;)\\
        &\theta(u)=
        \begin{cases}
            \nu(\;\{(v\in\mathcal{V}):(u,v)\in H\}\mid\{(v\in\mathcal{V}):(u,v)\in E\}\;)\qquad&\text{if $\tau(u)\neq 0$}\\
            0\qquad&\text{otherwise}
        \end{cases}
    \end{align*}
    Note that
    \begin{equation*}
        \EE_{\mathbf{V}}W_{\mathbf{V}}(u)=\sum_{j=0}^{L-1} (1-\tau(u))^j \tau(u)\theta(u)=\theta(u)(1-(1-\tau(u))^L).
    \end{equation*}
    Since $A$ is a $U$-event, we can write $A=A_U\times\mathcal{V}$ for some $A_U\subseteq\mathcal{U}$. So,
    \begin{align*}
        \EE_{\mathbf{V}}\Cov_P(A,\{W_{\mathbf{V}}(U)=1\})&=\EE_{\mathbf{V}}\sum_u P(U=u)(\ind_{A_U}(u)-P(A))W_{\mathbf{V}}(u)\\
        &=\sum_u P(U=u)(\ind_{A_U}(u)-P(A))\theta(u)(1-(1-\tau(u))^L).
    \end{align*}
    Meanwhile,
    \begin{align*}
        \Cov_P(A,H)&=\sum_{u,v}P(U=u,V=v)(\ind_{A_U}(u)-P(A))\ind_H(u,v)\\
        &=\sum_{u}P(U=u)(\ind_{A_U}(u)-P(A))\sum_v P(V=v\mid U=u)\ind_H(u,v)\\
        &=\sum_{u}P(U=u)(\ind_{A_U}(u)-P(A))\theta(u).
    \end{align*}
    Thus,
    \begin{align*}
        |\EE_{\mathbf{V}}\Cov_P(A,\{W_{\mathbf{V}}(U)=1\})-\Cov_P(A,H)|&\leq \sum_u P(U=u)(1-\tau(u))^L\\
        &=\sum_u \frac{\mu(u)\tau(u)}{\PP(E)}(1-\tau(u))^L.
    \end{align*}
    Finally, note that we have $(L+1)\tau(u)(1-\tau(u))^L\leq 1$ since we can interpret it as the probability of exactly one success out of $L+1$ independent trials of some experiment. Therefore, there exists a list $(v_1,v_2,...,v_L)$ satisfying our requirement.
\end{proof}

Now we upgrade Proposition \ref{prop: correlation} by using Proposition \ref{prop: sampling completion} to extract the information.

\begin{prop}[Failure of regularity implies correlation, stronger form]\label{prop: strong correlation}
    Let $x\in\mathcal{D}$, and write $B(x)=b,Y(x)=y,\beta=b[e]$. Let $L=\left\lceil\frac{400q}{c\varepsilon^2}\right\rceil$. Then, there exists an event $G$, that can be determined by using messages with at most $4^L$ values on each nonempty proper subset of $e$ (in other words, more formally, $G$ is a union of cells of some transcript on the nonempty proper subsets of $e$ with at most $4^L$ values per message), such that
    \begin{equation*}
        \Cov_{\PP_\beta}(Y=y,G)>\frac{\varepsilon^2}{400q}.
    \end{equation*}
\end{prop}

\begin{proof}
    By Proposition \ref{prop: correlation}, there exist $S\subsetneq I$ with $e\nsubseteq S$ and an $S$-event $H$ such that
    \begin{equation*}
        \Cov_{\PP_b}(Y=y,H)>\frac{\varepsilon^2}{40q}.
    \end{equation*}
    Apply Proposition \ref{prop: sampling completion} with
    \begin{equation*}
        \mathcal{U}=\mathcal{X}_e,\qquad\mathcal{V}=\mathcal{X}_{I\setminus e},\qquad E=\{B=b\},\qquad A=\{Y=y\}
    \end{equation*}
    to obtain a list $(v_1,v_2,...,v_L)$ and a random variable $W_{\mathbf{V}}$ such that
    \begin{equation*}
        \Cov_{\PP_b}(Y=y,\{W_{\mathbf{V}}(U)=1\})\geq \Cov_{\PP_b}(Y=y,H)-\frac{1}{(L+1)\PP(B=b)}>\frac{9\varepsilon^2}{400q}.
    \end{equation*}

    To compute the event $\{W_{\mathbf{V}}(U)=1\}$, one only needs to check the values of $B(u,v_j)$ and $\ind_H(u,v_j)$ for $1\leq j\leq L$, which can be determined by only consulting the messages on the nonempty proper subsets of $e$. Thus, we can determine $\{W_{\mathbf{V}}(U)=1\}$ by using a transcript on the nonempty proper subsets of $e$ with at most $4^L$ values per message.

    Finally, regularity allows us to pass from $\Cov_{\PP_b}$ to $\Cov_{\PP_{\beta}}$ by losing $4\varepsilon^2/200q$.
\end{proof}

We would like to keep track of the $B[e]$ values of all outcomes $x\in \mathcal{D}$ where the regularity fails. Let
\begin{equation*}
    \mathcal{J}=\{B[e](x):x\in \mathcal{D}\}.
\end{equation*}
Now, we define the potential candidate for the exceptional set that we would like to discard by
\begin{equation*}
    \widetilde{F}\coloneqq\{x\in\Omega:B[e](x)\in \mathcal{J}\}.
\end{equation*}
Note that $\mathcal{D}\subseteq\widetilde{F}$ and $\widetilde{F}$ is an $e$-event. If $\PP(\widetilde{F})$ is small, then $\widetilde{F}$ will have small cost and we will be done. So we will call it an \emph{unsuccessful round} if 
\begin{equation*}
    \PP(\widetilde{F})>\frac{\varepsilon}{4}.\qquad\text{(unsuccessful round)}
\end{equation*}

If an unsuccessful round occurs, we would like to refine $B$ invoking Proposition \ref{prop: strong correlation}.

\begin{notation}[Refinement for an unsuccessful round, $B'$]\label{notation: unsuccessful round}
    For any $\beta\in\mathcal{J}$, pick an $x\in\mathcal{D}$ such that $B[e](x)=\beta$. Apply Proposition \ref{prop: strong correlation} to obtain an event $G_{\beta}$ such that
    \begin{equation*}
        \Cov_{\PP_{\beta}}(Y=y(\beta),G_{\beta})>\frac{\varepsilon^2}{400q}
    \end{equation*}
    where we denote the corresponding $y$ by $y(\beta)$. Let $B'$ be the refinement of $B$ by adding all the messages defining $G_{\beta}$ for all $\beta$. Note that $B'$ has at most $K4^{LK^{r-1}}$ values per message, and all $G_{\beta}$ can be computed by using $B'[e]$ (in other words, every $G_{\beta}$ is a union of some cells of $B'[e]$).
\end{notation}

It is somewhat reasonable to expect the refinement $(B',Y)$ is ``more regular" than $(B,Y)$, since we add plenty of missing information to $B$ after all. We would like a numerical measure of our progress, and \emph{energy} is the perfect candidate. 

\begin{definition}[Energy]
    For any $y\in\mathcal{Y}$, let $p_y$ be the random variable $\PP(Y=y\mid B[e])$. Define the \emph{energy} by
    \begin{equation*}
        \mathcal{E}(B;Y)\coloneqq\sum_{y\in\mathcal{Y}}\EE_{\PP}[p_y^2].
    \end{equation*}
    Note that $0\leq \mathcal{E}(B;Y)\leq 1$ since $\sum_{y\in\mathcal{Y}}\EE_{\PP}[p_y^2]\leq\sum_{y\in\mathcal{Y}}\EE_{\PP}[p_y]=1$. Similarly, we use $p_y'$ to denote the random variable $\PP(Y=y\mid B'[e])$ and write $\mathcal{E}(B';Y)=\sum_{y\in\mathcal{Y}}\EE_{\PP}[p_y^{'2}]$.
\end{definition}

\begin{rem}
    The definition of the energy can be motivated this way. Intuitively, regularity fails when we lose information about $Y$, so we fix this by transporting the information about $Y$ to $B[e]$. So the more information regarding $Y$ is contained in $B[e]$, the better it is at achieving regularity. So the numerical measure for progress should be how well we can predict $Y$ given $B[e]$: on every $B[e]$-cell, we draw two $y$ independently, then the probability that they are equal is $\sum_{y\in\mathcal{Y}} p_y^2$, and averaging over all $B[e]$-cells gives us $\sum_{y\in\mathcal{Y}} \EE_{\PP}[p_y^2]$.
\end{rem}

\begin{prop}[Refinement does not decrease energy]\label{prop: energy difference}
    We have
    \begin{equation*}
        \mathcal{E}(B';Y)-\mathcal{E}(B;Y)=\sum_{y\in\mathcal{Y}} \EE_{\PP}[(p_y'-p_y)^2].
    \end{equation*}
\end{prop}

\begin{proof}
    It suffices to show that $\EE_{\PP}[p_y'p_y]=\EE_{\PP}[p_y^2]$. Note that
    \begin{equation*}
        \EE_{\PP}[p_y'p_y]=\EE_{\PP}\EE_{\PP}[p_y'p_y\mid B[e]]=\EE_{\PP}p_y\EE_{\PP}[p_y'\mid B[e]]
    \end{equation*}
    since $p_y$ is constant on the cells of $B[e]$. Direct computation shows that $\EE_{\PP}[p_y'| B[e]]=p_y$.
\end{proof}

\begin{prop}[Energy increment]\label{prop: energy increment}
    If an unsuccessful round occurs, we have
    \begin{equation*}
        \mathcal{E}(B';Y)-\mathcal{E}(B;Y)>\frac{\varepsilon^5}{10^6 q^2}.
    \end{equation*}
\end{prop}

\begin{proof}
    For any $\beta\in\mathcal{J}$, we have the corresponding $G_{\beta},y(\beta)$ as in Notation \ref{notation: unsuccessful round}, such that
    \begin{equation*}
        \Cov_{\PP_{\beta}}(Y=y(\beta),G_{\beta})>\frac{\varepsilon^2}{400q}.
    \end{equation*}
    To ease notation, we temporarily write $y=y(\beta)$ and $G=G_{\beta}$. Note that
    \begin{equation*}
        \EE_{\PP_{\beta}}[\ind_{\{Y=y\}}\ind_G]=\EE_{\PP_{\beta}}\EE_{\PP}[\ind_{\{Y=y\}}\ind_G\mid B'[e]]=\EE_{\PP_{\beta}}\ind_G\EE_{\PP}[\ind_{\{Y=y\}}\mid B'[e]]=\EE_{\PP_{\beta}}\ind_G p_y'
    \end{equation*}
    since $\ind_G$ is constant on the cells of $B'[e]$. Thus,
    \begin{equation*}
        \Cov_{\PP_{\beta}}(Y=y,G)=\EE_{\PP_{\beta}}[(\ind_{\{Y=y\}}-\PP_{\beta}(Y=y))\ind_G]=\EE_{\PP_{\beta}}[(p_y'-p_y)\ind_G].
    \end{equation*}
    By Cauchy--Schwarz inequality, we obtain
    \begin{equation*}
        \frac{\varepsilon^2}{400q}<\EE_{\PP_{\beta}}[(p_y'-p_y)\ind_G]\leq (\EE_{\PP_{\beta}}[(p_y'-p_y)^2])^{1/2}(\PP_{\beta}(G))^{1/2}\leq (\EE_{\PP_{\beta}}[(p_y'-p_y)^2])^{1/2}.
    \end{equation*}
    Finally, by Proposition \ref{prop: energy difference}, we conclude that
    \begin{align*}
        &\mathcal{E}(B';Y)-\mathcal{E}(B;Y)=\sum_{y\in\mathcal{Y}} \EE_{\PP}[(p_y'-p_y)^2]=\sum_{y\in\mathcal{Y}}\sum_{\beta}\PP(B[e]=\beta) \EE_{\PP_{\beta}}[(p_y'-p_y)^2]\\
        &\qquad\qquad\qquad\geq \sum_{\beta\in\mathcal{J}}\PP(B[e]=\beta) \EE_{\PP_{\beta}}[(p_{y(\beta)}'-p_{y(\beta)})^2]>\frac{\varepsilon^4}{400^2q^2}\sum_{\beta\in\mathcal{J}}\PP(B[e]=\beta)>\frac{\varepsilon^5}{10^6q^2}.
    \end{align*}
\end{proof}

Finally, we have all the ingredients ready to complete the proof.

\begin{proof}[Proof of $(R_{r-1},M_{r-1}\implies R_r)$]
    We start our refinement algorithm with the original transcript and $\tilde{q}=q$. Since energy cannot exceed $1$, Proposition \ref{prop: energy increment} says that the unsuccessful rounds can happen at most $\lceil10^6q^2/\varepsilon^5\rceil$ times. We are done when a successful round happens, and we only need to discard the exceptional sets in the last round. As for the upper bound for the values needed per message, there are at most $O_{q,\varepsilon}(1)$ many constants involved, and all of them depend only on $r,k,q,\varepsilon$.
\end{proof}

\printbibliography

@inproceedings{CFL83,
  author    = {Chandra, Ashok K. and Furst, Merrick L. and Lipton, Richard J.},
  title     = {Multi-party protocols},
  booktitle = {Proceedings of the Fifteenth Annual {ACM} Symposium
               on Theory of Computing},
  year      = {1983},
  pages     = {94--99},
}

@article {Szemeredi,
    AUTHOR = {Szemer\'edi, E.},
     TITLE = {On sets of integers containing no {$k$} elements in arithmetic
              progression},
   JOURNAL = {Acta Arith.},
  FJOURNAL = {Polska Akademia Nauk. Instytut Matematyczny. Acta Arithmetica},
    VOLUME = {27},
      YEAR = {1975},
     PAGES = {199--245},
   MRCLASS = {10L10},
  MRNUMBER = {369312},
MRREVIEWER = {S.\ L. G. Choi},
}

@article {Furstenberg,
    AUTHOR = {Furstenberg, Harry},
     TITLE = {Ergodic behavior of diagonal measures and a theorem of
              {S}zemer\'edi on arithmetic progressions},
   JOURNAL = {J. Analyse Math.},
  FJOURNAL = {Journal d'Analyse Math\'ematique},
    VOLUME = {31},
      YEAR = {1977},
     PAGES = {204--256},
   MRCLASS = {10L10 (10K10 28A65)},
  MRNUMBER = {498471},
MRREVIEWER = {Fran\c cois\ Aribaud},
}

@article {Gowers_higher,
    AUTHOR = {Gowers, W. T.},
     TITLE = {A new proof of {S}zemer\'edi's theorem},
   JOURNAL = {Geom. Funct. Anal.},
  FJOURNAL = {Geometric and Functional Analysis},
    VOLUME = {11},
      YEAR = {2001},
    NUMBER = {3},
     PAGES = {465--588},
   MRCLASS = {11B25 (11K38 11K45)},
  MRNUMBER = {1844079},
MRREVIEWER = {Hillel\ Furstenberg},
}

@article {Gowers_quadratic,
    AUTHOR = {Gowers, W. T.},
     TITLE = {A new proof of {S}zemer\'edi's theorem for arithmetic
              progressions of length four},
   JOURNAL = {Geom. Funct. Anal.},
  FJOURNAL = {Geometric and Functional Analysis},
    VOLUME = {8},
      YEAR = {1998},
    NUMBER = {3},
     PAGES = {529--551},
   MRCLASS = {11B25 (11N13)},
  MRNUMBER = {1631259},
MRREVIEWER = {D.\ R.\ Heath-Brown},
}

@article {Gowers_hypergraph,
    AUTHOR = {Gowers, W. T.},
     TITLE = {Hypergraph regularity and the multidimensional {S}zemer\'edi
              theorem},
   JOURNAL = {Ann. of Math. (2)},
  FJOURNAL = {Annals of Mathematics. Second Series},
    VOLUME = {166},
      YEAR = {2007},
    NUMBER = {3},
     PAGES = {897--946},
   MRCLASS = {05D10 (05C30 05C35 05C55 05C80 28D15)},
  MRNUMBER = {2373376},
MRREVIEWER = {G\'abor\ N.\ S\'ark\"ozy},
}

@article {Nagle_Rodl_Schacht,
    AUTHOR = {Nagle, Brendan and R\"odl, Vojt\v ech and Schacht, Mathias},
     TITLE = {The counting lemma for regular {$k$}-uniform hypergraphs},
   JOURNAL = {Random Structures Algorithms},
  FJOURNAL = {Random Structures \& Algorithms},
    VOLUME = {28},
      YEAR = {2006},
    NUMBER = {2},
     PAGES = {113--179},
   MRCLASS = {05C35 (05C65)},
  MRNUMBER = {2198495},
MRREVIEWER = {Jozef\ Skokan},
}

@article {Rodl_Skokan,
    AUTHOR = {R\"odl, Vojt\v ech and Skokan, Jozef},
     TITLE = {Regularity lemma for {$k$}-uniform hypergraphs},
   JOURNAL = {Random Structures Algorithms},
  FJOURNAL = {Random Structures \& Algorithms},
    VOLUME = {25},
      YEAR = {2004},
    NUMBER = {1},
     PAGES = {1--42},
   MRCLASS = {05D05 (05C65 05C75 60C05)},
  MRNUMBER = {2069663},
MRREVIEWER = {W.\ G.\ Brown},
}

@article{Tao06,
  author       = {Tao, Terence},
  title        = {A variant of the hypergraph removal lemma},
  journaltitle = {Journal of Combinatorial Theory, Series A},
  year         = {2006},
  volume       = {113},
  number       = {7},
  pages        = {1257--1280},
}

@inproceedings{Sze78,
  author    = {Szemer{\'e}di, Endre},
  title     = {Regular partitions of graphs},
  booktitle = {Probl{\`e}mes combinatoires et th{\'e}orie des graphes},
  series    = {Colloques Internationaux du CNRS},
  number    = {260},
  publisher = {CNRS},
  location  = {Paris},
  year      = {1978},
  pages     = {399--401}
}

@inproceedings{KM23,
  author    = {Kelley, Zander and Meka, Raghu},
  title     = {Strong bounds for 3-progressions},
  booktitle = {2023 IEEE 64th Annual Symposium on Foundations
               of Computer Science ({FOCS})},
  publisher = {IEEE},
  year      = {2023},
  pages     = {933--973},
}

\end{document}